\documentclass[11pt]{amsart}
\usepackage[margin=1in]{geometry}
\usepackage{amsmath,amssymb,amsthm,mathtools}
\usepackage[expansion=false]{microtype}
\usepackage{enumitem}
\usepackage{tikz}
\usepackage{mathpazo}
\usetikzlibrary{arrows.meta,decorations.pathreplacing}
\usepackage[colorlinks=true,linkcolor=blue,citecolor=blue,urlcolor=blue]{hyperref}

\numberwithin{equation}{section}
\renewcommand{\S}{\mbox{$\mathsection$}}
\newtheorem{theorem}{Theorem}[section]
\newtheorem{proposition}[theorem]{Proposition}
\newtheorem{lemma}[theorem]{Lemma}

\theoremstyle{definition}
\newtheorem{definition}[theorem]{Definition}
\theoremstyle{remark}
\newtheorem{remark}[theorem]{Remark}

\newcommand{\C}{\mathbb{C}}
\newcommand{\A}{\mathbb{A}}
\newcommand{\g}{\mathfrak{g}}
\newcommand{\sltwo}{\mathfrak{sl}_2}

\newcommand{\dd}{\partial}

\newcommand{\cO}{\mathcal{O}}

\newcommand{\cA}{\mathcal{A}}

\newcommand{\pv}{\mathfrak{X}}
\newcommand{\ch}{\mathrm{ch}}
\newcommand{\U}{\mathcal{U}}
\newcommand{\J}{\mathcal{J}}

\newcommand{\Ob}{\operatorname{Ob}}
\newcommand{\cc}{\widehat{C}}
\newcommand{\vac}{\mathbf{1}}
\newcommand{\eps}{\varepsilon}
\newcommand{\tr}{\operatorname{tr}}
\newcommand{\ad}{\operatorname{ad}}
\newcommand{\Chom}{\mathrm{Chom}}
\newcommand{\nn}[1]{\mathopen{:}#1\mathclose{:}}
\newcommand{\hp}[2]{H^{#1}_{\pi,#2}}
\newcommand{\Vir}{\mathsf{V}}
\newcommand{\bPhi}{\boldsymbol{\Phi}}
\newcommand{\bfeta}{\boldsymbol{\eta}}
\newcommand{\bmu}{\boldsymbol{\mu}}
\newcommand{\bxi}{\boldsymbol{\xi}}
\newcommand{\bups}{\boldsymbol{\upsilon}}
\newcommand{\bsig}{\boldsymbol{\sigma}}
\newcommand{\bA}{\mathbf{A}}
\newcommand{\bB}{\mathbf{B}}
\newcommand{\bT}{\mathbf{T}}
\newcommand{\bX}{\mathbf{X}}
\newcommand{\bY}{\mathbf{Y}}
\newcommand{\bS}{\mathbf{S}}

\title{Failure of Chiral Formality}
\author{Ahsan Z. Khan}
\address{Harvard University, Center of Mathematical Sciences and Applications, Cambridge, MA 02138}
\email{ahsankhan@g.harvard.edu}
\date{\today}

\begin{document}

\begin{abstract}
By Kontsevich's formality theorem, every Poisson bracket on affine space admits a deformation quantization. We show that the chiral analogue of this formality statement fails. For $N\ge6$, we construct a Poisson vertex bracket on the algebra $A_N$ of differential polynomials in $N$ variables which can be quantized to third order in $\hbar$, but not to fourth order. Consequently, the dg Lie algebra of vertex algebra cochains of $A_N$ is not formal. In our example the obstruction arises because the normally ordered $\mathfrak{sl}_2$ Casimir fails to be primary at the critical level. We reproduce the same obstruction as a two-loop anomaly in the Poisson vertex sigma model.
\end{abstract}

\maketitle

\section{Introduction}

Kontsevich \cite{Kon03} proved that the differential graded Lie algebra of Hochschild cochains of a polynomial algebra is formal, that is, $L_\infty$ quasi-isomorphic to its cohomology, the graded Lie algebra of polyvector fields. In particular, every Poisson bracket on affine space admits a deformation quantization. This paper disproves the chiral analogues of both statements.

Bakalov, De~Sole, Heluani and Kac \cite{BDSHK19} introduced,
for a vertex algebra $V$, a complex $C^\bullet_{\ch}(V,V)$
of vertex algebra cochains analogous to the Hochschild cochain
complex of an associative algebra. As in the Hochschild case,
the shifted complex $C^\bullet_{\ch}(V,V)[1]$ carries a natural
differential graded Lie algebra structure. Now consider the free commutative vertex algebra on $N$ even
generators, that is, the algebra of differential polynomials
\begin{equation}\label{eq:AN}
A_N=\C\bigl[\dd^j\phi^i\bigm| 1\le i\le N,\ j\ge0\bigr],
\qquad \dd(\dd^j\phi^i)=\dd^{j+1}\phi^i,
\end{equation}
with $Y(a,z)b=(e^{z\dd}a)b$, and denote $\g_N=C^\bullet_{\ch}(A_N,A_N)[1]$.
An analogue of the Hochschild--Kostant--Rosenberg theorem
\cite{BDSK21} identifies the cohomology of $\g_N$ with the
graded Lie algebra $\pv(A_N)[1]$ of variational polyvector
fields equipped with the variational Schouten bracket.

As in \cite{Kon03}, formality of $\g_N$ would imply that
every Poisson vertex bracket on $A_N$ admits a formal
quantization. We instead construct an explicit family of Poisson vertex algebras which do not quantize.

\begin{theorem}\label{thm:main}
For $N\ge6$, the differential graded Lie algebra $\g_N$ is not formal. Equivalently, there is no $L_\infty$ quasi-isomorphism between the dg Lie algebra $\g_N$ and the dg Lie algebra $\pv(A_N)[1]$ of variational polyvector fields.
\end{theorem}

We deduce Theorem~\ref{thm:main} by specifying an explicit Poisson vertex algebra that cannot be quantized. Write $\sltwo=\sltwo(\C)$, let $\kappa(x,y)=\tr_{\C^2}(xy)$ be its trace form, and fix dual bases $e_a$, $e^a$ of $\sltwo$, so that $\kappa(e_a,e^b)=\delta_a^b$. We take the generators of $A_N$ to be as follows: three currents $J_x$, depending linearly on $x\in\sltwo$, a stress tensor $T$, and the fields
\[
\U=\{X,Y,S_1,\ldots,S_{N-6}\}.
\]
Give $X$ conformal weight $w_X=\tfrac12$ and every other field $U\in\U$ the conformal weight $w_U=\tfrac52$. Let
\[
C=\sum_a J_{e_a}J_{e^a}\in A_N
\]
be the quadratic Casimir of the currents, and consider the $\lambda$-brackets
\begin{equation}\label{eq:intro-pva}
\begin{aligned}
\{T_\lambda T\}&=(\dd+2\lambda)T, &\qquad \{T_\lambda J_x\}&=(\dd+\lambda)J_x, &\qquad \{J_x{}_\lambda J_y\}&=J_{[x,y]},\\
\{T_\lambda U\}&=(\dd+w_U\lambda)U, & \{X_\lambda Y\}&=C, &&
\end{aligned}
\end{equation}
for $x,y\in\sltwo$ and $U\in\U$, with all other brackets between generators taken to vanish.

\begin{theorem}\label{thm:obstruction}
Let $N\ge6$. The brackets \eqref{eq:intro-pva} define a Poisson vertex algebra structure $\pi$ on $A_N$. This Poisson vertex algebra can be quantized to third order: there is a vertex algebra structure on $A_N[\hbar]/(\hbar^4)$, with vacuum $\vac$ and translation operator $\dd$, which reduces to the commutative one modulo $\hbar$ and whose $\lambda$-bracket is $\hbar\pi+O(\hbar^2)$. It cannot be quantized to fourth order, even if the vacuum is not required to be preserved. In particular, $\pi$ admits no formal quantization.
\end{theorem}

Theorem~\ref{thm:main} then follows from Theorem~\ref{thm:obstruction} by a chiral version of the familiar argument that formality yields quantization.

The mechanism behind Theorem~\ref{thm:obstruction} is a quantum correction to the Casimir. Classically, $C$ has two properties: it commutes with the currents, by invariance of the Casimir tensor, and it is a primary field of conformal weight two for $T$, which matches the weight $w_X+w_Y-1=2$ that $\{X_\lambda Y\}$ must have. These two properties are what make \eqref{eq:intro-pva} satisfy the Jacobi identity (see \S\ref{sec:example}). In a quantization we may take $[X_\lambda Y]=\hbar\cc$, where $\cc=\sum_a\nn{J_{e_a}J_{e^a}}$ is the normally ordered Casimir, and we may also add a central term $k\hbar^2\kappa(x,y)\lambda$, a level, to the bracket of two currents. The correction term in the noncommutative Wick formula, a double contraction, then spoils both properties of $C$. First, $\cc$ commutes with the currents only up to a term proportional to $k+2$, so the Jacobi identity at order $\hbar^3$ forces the critical level $k=-2$. Second, at the critical level
\begin{equation}\label{eq:intro-anomaly}
[T_\lambda\cc]=\hbar(\dd+2\lambda)\cc-\hbar^3\lambda^3\vac+O(\hbar^4),
\end{equation}
so $\cc$ is no longer primary. Since $[X_\lambda Y]=\hbar\cc$, the scalar term in \eqref{eq:intro-anomaly} violates the Jacobi identity for $T,X,Y$ at order $\hbar^4$. Most of the paper is devoted to showing that no choice made at lower orders can cancel this anomaly.

\begin{remark}\label{rem:N}
We expect the bound $N\ge6$ in Theorem~\ref{thm:main} to be an artifact of our construction, and $\g_N$ to be non-formal for every $N\ge1$. In other words, already the vertex algebra cochains of the algebra of differential polynomials in a single variable should fail to be formal. Calculations we have performed support this expectation.
\end{remark}

\begin{remark}\label{rem:other-witnesses}
The Poisson vertex algebra \eqref{eq:intro-pva} is just a convenient choice we have made, and is probably far from the only example of this kind. We expect many other families of examples that witness the non-formality of vertex algebra cochains, either through Poisson vertex brackets that cannot be quantized or by directly exhibiting a higher $L_\infty$ bracket on the cohomology that cannot be removed.
\end{remark}

\subsection{Outline of the Proof}

The proof is based on a deformation--obstruction argument. We write a quantization as $m=m_0+\hbar m_1+\hbar^2m_2+\cdots$, where $m_0$ is the commutative vertex algebra structure of $A_N$ and the $\lambda$-bracket of $m_1$ is $\pi$, and construct it order by order in $\hbar$. At each order there are two kinds of data: counterterms $m_n$, which may be chosen freely subject to a linear equation, and obstructions, which must vanish. In \S\ref{sec:orders} we show that the obstruction to passing from order $n$ to order $n+1$ is a class in the third variational Poisson cohomology $H^3_\pi$ of $\pi$. This class does not depend on the counterterm at order $n$, although it may depend on the earlier ones. The counterterms at order $n$, up to equivalence, form an affine space over $H^2_\pi$. For our $\pi$ the problem is therefore to classify the second-order terms that admit a third-order completion, and then to compute the fourth-order obstruction as a function on that space:
\[
\begin{array}{c|c|c|c}
 & \text{Fixed Coefficients }  & \text{Counterterm} & \text{Obstruction}\\ \hline
 n=2 & m_1 & m_2 & [\J_3]\\
 n=3 & m_1,\ m_2 & m_3 & [\J_4]
\end{array}
\]
The counterterm $m_2$ that we choose in the first row is part of the fixed data in the second. Thus $[\J_4]$ is independent of $m_3$, but it may depend on $m_2$. We therefore have to find which choices of $m_2$ admit a third-order completion and compute the fourth-order obstruction for each of them.

Both steps are organized by an auxiliary grading (\S\ref{subsec:grading}) in which $|T|=|J_x|=|\hbar|=2$ and $|U|=3$ for $U\in\U$, and in which the Poisson differential has degree $-2$. For lifts that are homogeneous for this grading, the second-order terms are measured by $\hp{2}{-4}$ and the fourth-order obstruction lies in $\hp3{-8}$. The main argument has four steps.
\begin{enumerate}[label=(\arabic*)]
\item In \S\ref{sec:family} we quantize \eqref{eq:intro-pva} with central terms $\gamma\hbar^2\lambda^3$ for the Virasoro field and $k\hbar^2\kappa(x,y)\lambda$ for the currents. The first obstruction vanishes if and only if $k=-2$. This produces a line of second-order terms, parametrized by $\gamma$.
\item In \S\ref{sec:h2} we prove that $\hp2r=0$ for $r<-4$ and $\hp2{-4}=\C\,[\Vir]$, where $\Vir$ is the Virasoro cocycle. Thus the level is rigid, the Virasoro coefficient is the only parameter, and the line of step~(1) exhausts the homogeneous second-order terms.
\item In \S\ref{sec:h3} we compute the obstruction map $\Ob_4\colon\A^1_\gamma\to\hp3{-8}$, $\gamma\mapsto[\cA]$, on this line. The anomaly $\cA$ is the trivector with $\cA_{\lambda,\mu}(T,X,Y)=-\lambda^3\vac$, coming from \eqref{eq:intro-anomaly}. It does not involve $\gamma$, and an explicit linear functional shows that $[\cA]\ne0$.
\item In \S\ref{sec:all} we remove the homogeneity assumption. For an arbitrary lift, the fourth-order obstruction depends at most quadratically on the class $u\in H^2_\pi$ of the second-order term. Counting degrees and using step~(2), we show that its component of degree $-8$ equals $[\cA]$ for every $u$.
\end{enumerate}
As a bonus, in \S\ref{sec:physics} we rederive the anomaly from the three-dimensional holomorphic-topological sigma model of \cite{KZ25}.  There a single two-loop graph, with four vertices and five edges, accounts for both the critical level and the Wick contraction, and it reproduces the anomaly precisely.

\subsection{Relation to Other Work}
Poisson vertex algebras arise as classical limits of vertex algebras, and formal deformations of both were first formulated by Li \cite{Li04}. Bakalov and De~Sole \cite[\S1.6]{BDS09} proposed examples of freely generated Poisson vertex algebras that do not arise as ``semiclassical'' limits. These examples do, however, admit formal quantizations in our sense.\footnote{For instance consider their example $\{e_\lambda f\}=h^d$, $d\ge2$, set $H=\hbar h$, $E=\hbar e$ and $F=(-\hbar)^d f$ in their freely generated vertex algebra $V^d_{-1}$. Then $[H_\lambda H]=-\hbar^2\lambda\vac$, $[H_\lambda E]=\hbar E$, $[H_\lambda F]=-\hbar F$, and $[E_\lambda F]=\hbar\nn{\bigl(H-\hbar(\lambda+\dd)\bigr)^d\vac}$. The central term first appears at order $\hbar^2$, as allowed by Definition~\ref{def:lift}. Symmetrized normal products of jets identify the $\hbar$-adic completion of the $\C[\hbar]$-vertex subalgebra generated by $H,E,F$ with $A_3[[\hbar]]$ compatibly with translation.}

Butson and Nair \cite{BN26} developed an order-by-order deformation--obstruction theory controlled by chiral Poisson cohomology. The deformation--obstruction theory of \S\ref{sec:orders} is developed independently of theirs, directly in terms of the vertex algebra cochains of \cite{BDSHK19}.

Beilinson and Drinfeld \cite[\S0.9]{BD04} posed the problem of quantizing coisson algebras on a curve. Tamarkin \cite[Conj.~4.1]{Tam02} formulated a chiral analogue of Kontsevich's formality conjecture for free commutative chiral algebras on a curve. Our example obstructs quantization even in this more general setting, where translation invariance is no longer imposed.\footnote{Indeed, suppose $\pi$ admitted a chiral quantization modulo~$\hbar^6$ on the affine line. Restricting to functions of coordinate differences gives vertex operations on polynomial sections $A_N[z]$ with translation $\dd-\dd_z$ and singular bracket $\C[z]$-linear in its second argument (cf.~\cite[App.~A]{BDSHK19}). Since $\{T_\lambda a\}|_{\lambda=0}=\dd a$ on constant sections, any lift $\widetilde T$ gives a connection by derivations $\nabla=\hbar^{-1}\widetilde T_{(0)}-(\dd-\dd_z)=\dd_z+O(\hbar)$ modulo $\hbar^5$. Successive integration gives each generator a unique horizontal lift from $z=0$. Symmetrized normal products of these lifts and their jets identify $\ker\nabla$ with $A_N[\hbar]/(\hbar^5)$ compatibly with translation, contradicting Theorem~\ref{thm:obstruction}.}

\section*{Acknowledgements} I thank Keyou Zeng and Davide Gaiotto for many stimulating discussions on formality and its connection to perturbative quantum field theory. We also acknowledge the use of AI (GPT 6-Astra and Claude Opus 5.5) in helping to develop and refine the ideas, examples and calculations in the paper. Research supported by the Harvard Center of Mathematical Sciences and Applications. 
\section{Vertex Algebra Cochains and Quantization}\label{sec:cochains}

Throughout this section $A=A_N$ is the algebra of differential
polynomials \eqref{eq:AN}, with $N\ge1$. A quantization deforms
both the normally ordered product and the $\lambda$-bracket of $A$.
We will see that the obstruction to extending a quantization by
one order can be computed from the $\lambda$-bracket alone
(Proposition~\ref{prop:orders}).

\subsection{Poisson Vertex Brackets and Vertex Algebra Cochains}
\label{subsec:chiral}

Let $V$ be a purely even $\C[\dd]$-module. By a
\emph{$\lambda$-bracket} on $V$ we mean a bilinear map
$V\times V\to V[\lambda]$, $(a,b)\mapsto\{a_\lambda b\}$,
satisfying sesquilinearity and skew-symmetry,
\begin{equation}\label{eq:sesqui}
\{\dd a_\lambda b\}=-\lambda\{a_\lambda b\},\qquad
\{a_\lambda\dd b\}=(\dd+\lambda)\{a_\lambda b\},\qquad
\{b_\lambda a\}=-\{a_{-\lambda-\dd}b\}.
\end{equation}
In the last expression $\dd$ acts on the coefficients of
$\{a_\mu b\}$. The Jacobi identity for the bracket is
\begin{equation}\label{eq:jacobi}
\{a_\lambda\{b_\mu c\}\}-\{b_\mu\{a_\lambda c\}\}
-\{\{a_\lambda b\}_{\lambda+\mu}c\}=0.
\end{equation}

A \emph{Poisson vertex algebra} is a unital commutative
differential algebra with a $\lambda$-bracket satisfying
\eqref{eq:jacobi} and the Leibniz rule
\[
\{a_\lambda bc\}=\{a_\lambda b\}c+b\{a_\lambda c\}.
\]
By skew-symmetry, the corresponding rule in the first argument is
\[
\{ab_\lambda c\}
=\{a_{\lambda+\dd}c\}_{\to}b+\{b_{\lambda+\dd}c\}_{\to}a,
\]
where $\dd$ acts to the right. On $A$, any skew-symmetric
prescription of the brackets $\{\phi^i{}_\lambda\phi^j\}$
extends uniquely by sesquilinearity and the two Leibniz rules.
The resulting bracket is a \emph{Poisson vertex bracket} if and
only if \eqref{eq:jacobi} holds on triples of generators
\cite{BDK09}.

To study quantizations of Poisson vertex brackets, it is
convenient to encode the normally ordered product and the
$\lambda$-bracket of a vertex algebra in a single binary
operation. We use the operadic description of vertex algebras
due to Bakalov, De~Sole, Heluani and Kac \cite{BDSHK19},
based on the chiral operad of Beilinson and Drinfeld \cite{BD04}.

Write $\cO^{\star T}_k$ for the algebra of translation-invariant
rational functions of $z_1,\ldots,z_k$ with poles only along
the diagonals. A $k$-ary chiral operation on $V$ is a linear map
\[
f\colon V^{\otimes k}\otimes\cO^{\star T}_k
\longrightarrow V[\lambda_1,\ldots,\lambda_k]/
(\dd+\lambda_1+\cdots+\lambda_k)
\]
satisfying the sesquilinearity conditions of
\cite[(6.12)]{BDSHK19}. For $k\ge1$ we usually eliminate the
last variable by setting
$\lambda_k=-\dd-\lambda_1-\cdots-\lambda_{k-1}$.

These operations form an operad $P^{\ch}(V)$. Writing $\Pi$ for
parity reversal, the spaces
\[
W^{\ch}_{k-1}(\Pi V)=P^{\ch}(\Pi V)(k)^{S_k},\qquad k\ge0,
\]
form a graded Lie algebra under the bracket defined by operadic
insertions.\footnote{For both chiral and conformal operations
we use $[f,g]=(-1)^{ij}[f,g]_{\mathrm{BDSHK}}$ in degrees $i,j$,
where the bracket on the right is that of \cite[(3.16)]{BDSHK19}.
The two conventions are related by multiplication by
$(-1)^{i(i-1)/2}$ in degree $i$. Our convention gives the sign
in \eqref{eq:jacobiator}.}
By \cite[Thm.~6.12]{BDSHK19}, elements $m\in W^{\ch}_1(\Pi V)$
with $[m,m]=0$ correspond to vertex algebra structures on $V$
with translation operator $\dd$. Here and below we allow
non-unital vertex algebras. The normally ordered product and the
$\lambda$-bracket are recovered by evaluating $m$ on two
rational functions \cite[(6.30), (6.32)]{BDSHK19},
\[
\begin{aligned}
m_{\lambda,-\lambda-\dd}(a,b;(z_2-z_1)^{-1})
  &=\nn{ab}+\int_0^\lambda [a_\nu b]\,d\nu,\\
m_{\lambda,-\lambda-\dd}(a,b;1)&=[a_\lambda b].
\end{aligned}
\]

Applying this construction to the commutative vertex algebra
$A$, whose vertex algebra structure we denote by $m_0$, gives
the differential graded Lie algebra of shifted vertex algebra
cochains
\begin{equation}\label{eq:g}
\g=C^\bullet_{\ch}(A,A)[1],\qquad
\g^j=W^{\ch}_j(\Pi A),\qquad d=[m_0,-].
\end{equation}
In particular, the unary cochains are the elements of
$\g^0=\operatorname{End}_{\C[\dd]}(A)$.

The evaluation at the constant function $1$ that recovers the
$\lambda$-bracket from a vertex algebra structure makes sense
in every arity. We call the resulting operation
\begin{equation}\label{eq:symbol-def}
\bar f(a_1,\ldots,a_k)=f(a_1,\ldots,a_k;1)
\end{equation}
the \emph{symbol} of $f$. It is a conformal operation, that is,
a map $V^{\otimes k}\to V[\lambda_1,\ldots,\lambda_k]/
(\dd+\lambda_1+\cdots+\lambda_k)$ for which applying $\dd$ to
the $i$-th argument amounts to multiplication by $-\lambda_i$.
Writing $\Chom(V)$ for the operad of conformal operations,
the symbol map is a morphism of operads
$P^{\ch}(V)\to\Chom(V)$ \cite[(3.33)]{BDSK21}. In particular,
\[
\overline{[f,g]}=[\bar f,\bar g].
\]
For a skew-symmetric binary conformal operation $\beta$, the
bracket on the right is familiar from the Jacobi identity.
Indeed, $\beta$ is a $\lambda$-bracket and its Jacobiator is
\begin{equation}\label{eq:jacobiator}
\tfrac12[\beta,\beta]_{\lambda,\mu}(a,b,c)
=\beta_\lambda(a,\beta_\mu(b,c))
-\beta_\mu(b,\beta_\lambda(a,c))
-\beta_{\lambda+\mu}(\beta_\lambda(a,b),c).
\end{equation}
Here and below $\lambda$ and $\mu$ correspond to the first
and second arguments, respectively.

Since the commutative vertex algebra $A$ has zero
$\lambda$-bracket, $\bar m_0=0$ and hence
\begin{equation}\label{eq:symbol-d}
\overline{df}=[\bar m_0,\bar f]=0
\qquad\text{for all }f\in\g.
\end{equation}
Thus the symbol of a cocycle depends only on its cohomology
class. To describe the conformal operations that arise in
this way, we recall the notion of a variational polyvector
field \cite{DSK13}.

For $k\ge1$, a \emph{variational $k$-vector} on $A$ is a
skew-symmetric $k$-ary conformal operation satisfying the
Leibniz rule in the last argument, hence by skew-symmetry
the corresponding rules in all arguments. We write $\pv^k(A)$
for the space of such operations and set $\pv^0(A)=A/\dd A$.
Since $A$ is freely generated as a differential algebra, a
variational $k$-vector is determined by its values on $k$-tuples
of generators, which can be prescribed arbitrarily subject to
skew-symmetry \cite{BDSK20}. The bracket of conformal operations
restricts to the \emph{variational Schouten bracket} on
$\pv(A)[1]$, where $\pv(A)=\bigoplus_{k\ge0}\pv^k(A)$.
In particular, by \eqref{eq:jacobiator}, a bivector $\pi$ is
a Poisson vertex bracket if and only if $[\pi,\pi]=0$.

Bakalov, De~Sole and Kac proved the following analogue of the
Hochschild--Kostant--Rosenberg theorem.

\begin{theorem}[{\cite[Thm.~6.8]{BDSK21}}]\label{thm:symbol}
The symbol of a $d$-cocycle in $\g^{k-1}$ is a variational
$k$-vector, and the symbol map induces an isomorphism
\begin{equation}\label{eq:symbol}
H^{k-1}(\g,d)=H^k_{\ch}(A,A)
\xrightarrow{\ \sim\ }\pv^k(A),\qquad [f]\longmapsto\bar f .
\end{equation}
\end{theorem}

Since taking symbols commutes with brackets, \eqref{eq:symbol}
identifies $H^\bullet(\g,d)$ with the graded Lie algebra
$\pv(A)[1]$. In arity one the symbol map is the identity, so
the $d$-cocycles in $\g^0$ are precisely the derivations of $A$
commuting with $\dd$.

\subsection{Quantization and Formality}\label{subsec:quantization}

Fix a Poisson vertex bracket $\pi$ on $A$ and put
$R_n=\C[\hbar]/(\hbar^{n+1})$ for $n\ge1$.

\begin{definition}\label{def:lift}
A \emph{quantization of $\pi$ through order $n$}, or a
\emph{lift of $\pi$ through order $n$}, is an $R_n$-linear
vertex algebra structure on $A\otimes R_n$ with translation
operator $\dd$, reducing to $m_0$ modulo $\hbar$, such that
\[
[a_\lambda b]\equiv\hbar\pi_\lambda(a,b)\pmod{\hbar^2}.
\]
We impose no vacuum axiom. A \emph{formal quantization} is a
compatible system of lifts through all orders.
\end{definition}

In terms of vertex algebra cochains, a lift through order $n$
is an element
\[
m=m_0+S,\qquad S=\sum_{i=1}^n\hbar^im_i,\qquad m_i\in\g^1,
\]
with $\bar m_1=\pi$, satisfying the Maurer--Cartan equation
\begin{equation}\label{eq:master}
\tfrac12[m,m]=dS+\tfrac12[S,S]\equiv0\pmod{\hbar^{n+1}}.
\end{equation}
For a formal quantization, the same equation holds in
$\g[[\hbar]]$.

\begin{proposition}\label{prop:formal-quantization}
If $\g$ is formal, then every Poisson vertex bracket on $A$
admits a formal quantization.
\end{proposition}

\begin{proof}
By formality and Theorem~\ref{thm:symbol}, there is an
$L_\infty$ quasi-isomorphism
\[
F\colon\pv(A)[1]\longrightarrow\g,
\]
where the source has zero differential, the variational
Schouten bracket and no higher brackets. Under \eqref{eq:symbol},
$F_1$ induces a graded Lie algebra automorphism of $\pv(A)[1]$.
Precomposing $F$ with the inverse of this automorphism, we may
assume that $\overline{F_1(P)}=P$ for all $P\in\pv(A)$.

Since $[\pi,\pi]=0$, the element $\hbar\pi$ satisfies the
Maurer--Cartan equation in $\pv(A)[1][[\hbar]]$. Its image
\[
S=\sum_{i\ge1}\frac{\hbar^i}{i!}F_i(\pi,\ldots,\pi)
\]
therefore satisfies $dS+\tfrac12[S,S]=0$. As
$\overline{F_1(\pi)}=\pi$, this gives a formal quantization
of $\pi$.
\end{proof}

Thus Theorem~\ref{thm:main} follows from
Theorem~\ref{thm:obstruction}.

In the lifts we construct in \S\ref{sec:family}, the
$\lambda$-bracket of two generators involves a normally
ordered product of currents. Checking the Jacobi identity
therefore requires computing the bracket of a third generator
with this product. We recall the relevant vertex algebra
identities \cite[\S6.1]{BDSHK19}.

The $\lambda$-bracket of a lift satisfies \eqref{eq:sesqui}
and \eqref{eq:jacobi}, and $\dd$ acts as a derivation of the
normally ordered product. Writing
$[a_\lambda b]=\sum_{j\ge0}\lambda^j a_{(j)}b/j!$, we have
quasi-commutativity and quasi-associativity,
\begin{align}
\nn{ab}-\nn{ba}
  &=\int_{-\dd}^0[a_\lambda b]\,d\lambda,
    \label{eq:quasicomm}\\
\nn{\nn{ab}c}-\nn{a\nn{bc}}
  &=\sum_{j\ge0}\frac{
    \nn{(\dd^{j+1}a)(b_{(j)}c)}
    +\nn{(\dd^{j+1}b)(a_{(j)}c)}}{(j+1)!}.
    \label{eq:quasiassoc}
\end{align}
The analogue of the Leibniz rule is the noncommutative Wick
formula
\begin{equation}\label{eq:wick}
[a_\lambda\nn{bc}]
=\nn{[a_\lambda b]c}+\nn{b[a_\lambda c]}
 +\int_0^\lambda[[a_\lambda b]_\nu c]\,d\nu .
\end{equation}
Since each bracket is divisible by $\hbar$, the integral is
$O(\hbar^2)$. At order $\hbar$ we recover the Leibniz rule
for $\pi$.

\begin{remark}\label{rem:ope}
For readers more used to working with operator product expansions,
we recall the dictionary \cite{Kac98}. If
\[
a(z)b(w)\sim\sum_{j\ge0}\frac{(a_{(j)}b)(w)}{(z-w)^{j+1}},
\qquad\text{then}\qquad
[a_\lambda b]=\sum_{j\ge0}\frac{\lambda^j}{j!}\,a_{(j)}b,
\qquad \nn{ab}=a_{(-1)}b .
\]
Thus the $\lambda$-bracket records the singular part of the
operator product, with $\lambda^j/j!$ standing for a pole of
order $j+1$, the normally ordered product is its regular term
at $z=w$, and $\dd$ is $\dd_w$. Sesquilinearity expresses the
rules of differentiating OPEs, skew-symmetry \eqref{eq:sesqui}
follows from mutual locality, and the Jacobi identity
\eqref{eq:jacobi} expresses the associativity of iterated
operator products. The Wick formula \eqref{eq:wick} computes
the singular part of the operator product of a field with a normally ordered
product: the first two terms are the single contractions,
and the integral term records the double contractions.
\end{remark}

\subsection{Extending a Quantization}\label{sec:orders}

We now consider the problem of solving \eqref{eq:master}
one order at a time. At first order we must find a
$d$-cocycle $m_1$ with symbol $\pi$. Such a cocycle exists
by Theorem~\ref{thm:symbol}. At second order we must solve
\[
dm_2=-\tfrac12[m_1,m_1].
\]
The right-hand side is a $d$-cocycle with symbol
$-\tfrac12[\pi,\pi]=0$, so it is a coboundary by the same
theorem. Thus every Poisson vertex bracket on $A$ admits a
quantization through order $2$.

The first obstruction can therefore occur at order $3$, where
the equation is
\[
dm_3=-[m_1,m_2].
\]
By the graded Jacobi identity, $[m_1,m_2]$ is again a
$d$-cocycle. Its symbol, however, may depend on the choice of
$m_2$. Indeed, replacing $m_2$ by $m_2+p$ for a $d$-cocycle
$p\in\g^1$ changes this symbol by
\[
\overline{[m_1,p]}=[\pi,P],\qquad P=\bar p\in\pv^2(A).
\]
Notice that the difference between the symbols of two choices
of $m_2$ is a bivector, even though $\bar m_2$ itself need
not satisfy the Leibniz rules.

We are thus led to consider the differential $d_\pi=[\pi,-]$,
which squares to zero since $[\pi,\pi]=0$. We write
\begin{equation}\label{eq:dpi}
d_\pi\colon\pv^k(A)\longrightarrow\pv^{k+1}(A),
\qquad H^k_\pi=H^k(\pv^\bullet(A),d_\pi).
\end{equation}
The groups $H^k_\pi$ are the \emph{variational Poisson
cohomology} of $\pi$. For $A_N$ they agree with classical
Poisson vertex algebra cohomology \cite[Thm.~5.2]{BDSHKV21}.
On bivectors, $d_\pi$ is the linearization of the Jacobi
identity at $\pi$. Writing $\{a_\lambda b\}=\pi_\lambda(a,b)$
and taking the coefficient of $t$ in the Jacobiator of
$\pi+tP$, we obtain
\begin{equation}\label{eq:dpiP}
\begin{aligned}
(d_\pi P)_{\lambda,\mu}(a,b,c)
={}&\{a_\lambda P_\mu(b,c)\}+P_\lambda(a,\{b_\mu c\})\\
   &-\{b_\mu P_\lambda(a,c)\}-P_\mu(b,\{a_\lambda c\})\\
   &-\{P_\lambda(a,b)_{\lambda+\mu}c\}
    -P_{\lambda+\mu}(\{a_\lambda b\},c).
\end{aligned}
\end{equation}

Suppose now that our choice of $m_2$ admits an extension to
third order. We have just seen that $m_2+p$ also admits such
an extension precisely when $d_\pi P=0$. To understand the
role of exact bivectors, we consider changes of variables.

A \emph{change of variables} is a $\C[[\hbar]]$-linear
automorphism $G=1+\sum_{i\ge1}\hbar^iG_i$ of $A[[\hbar]]$
commuting with $\dd$. It acts on cochains by transport,
\[
(G\cdot f)(a_1,\ldots,a_k;h)
=Gf(G^{-1}a_1,\ldots,G^{-1}a_k;h).
\]
This action commutes with brackets and with taking symbols.
For $D\in\g^0$ and $j\ge1$, we have
$\exp(\hbar^jD)\cdot f=\exp(\hbar^j[D,-])f$.
We act on lifts through order $n$ by reducing modulo
$\hbar^{n+1}$. Since
\[
(G\cdot m)_1=m_1-dG_1,
\]
the first coefficient still has symbol $\pi$. We call two
lifts related by a change of variables \emph{equivalent}.
In particular, any two first-order lifts are equivalent by
Theorem~\ref{thm:symbol}.

For example, let $D$ be a derivation of $A$ commuting with
$\dd$. Then $G=\exp(\hbar D)$ preserves $m_0$ and leaves the
first coefficient $m_1$ unchanged, while
\[
(G\cdot m)_2=m_2+[D,m_1],\qquad
\overline{(G\cdot m)_2}-\bar m_2=[D,\pi]=-d_\pi D.
\]
Thus exact bivectors arise from changes of variables preserving
$m_1$. We will see that, up to such changes of variables,
the freedom in choosing an extendible second-order term is
measured precisely by $H^2_\pi$.

The same considerations apply at every order. Let
$m=m_0+\hbar m_1+\cdots+\hbar^n m_n$ be a lift through
order $n$. Equating the coefficient of $\hbar^{n+1}$ in
\eqref{eq:master} to zero gives the equation for $m_{n+1}$,
\begin{equation}\label{eq:extend}
dm_{n+1}=-O_{n+1},\qquad
O_{n+1}=\tfrac12\sum_{i=1}^n[m_i,m_{n+1-i}].
\end{equation}
We call $m_n$ the \emph{counterterm} at order $n$ and write
\[
\J_{n+1}=\J_{n+1}(m)=\overline{O_{n+1}}.
\]
The advantage of passing to the symbol is that the obstruction
can be computed directly from the $\lambda$-bracket. We distinguish
between extending a given lift and finding an extension after
varying its last counterterm.

\begin{proposition}\label{prop:orders}
Let $m$ be a lift of $\pi$ through order $n<\infty$.
\begin{enumerate}[label=(\alph*)]
\item The obstruction $\J_{n+1}(m)$ is a $d_\pi$-closed
variational trivector, given by the coefficient of
$\hbar^{n+1}$ in the Jacobiator of the $\lambda$-bracket
of $m$. The lift $m$ extends to order $n+1$ if and only if
$\J_{n+1}(m)=0$.

\item Suppose $n\ge2$. The cohomology class
\[
[\J_{n+1}(m)]\in H^3_\pi
\]
depends only on $m_1,\ldots,m_{n-1}$. It vanishes if and
only if some choice of $m_n$ admits an extension to
order $n+1$.

\item When this class vanishes, the extendible choices
of $m_n$, modulo changes of variables preserving the lower
coefficients and congruent to the identity modulo
$\hbar^{n-1}$, form an affine space over $H^2_\pi$.
\end{enumerate}
\end{proposition}

We first record the effect of a change of variables on the
obstruction and on the last counterterm.

\begin{lemma}\label{lem:change}
Every change of variables $G$ preserves the obstruction:
\[
\J_{n+1}(G\cdot m)=\J_{n+1}(m).
\]
For $n\ge2$, the changes of variables in
Proposition~\ref{prop:orders}(c) are precisely those of
the form
\begin{equation}\label{eq:G}
G=\exp(\hbar^{n-1}D)(1+\hbar^nE)
\pmod{\hbar^{n+1}},
\qquad D,E\in\g^0,\qquad dD=0.
\end{equation}
Their action on the last counterterm is given by
\begin{equation}\label{eq:G-effect}
(G\cdot m)_n=m_n+[D,m_1]-dE,
\qquad
\overline{(G\cdot m)_n}=\bar m_n-d_\pi D.
\end{equation}
\end{lemma}

\begin{proof}
Transport preserves brackets and $G\equiv1$ modulo $\hbar$.
Truncating the transported lift at order $n$ therefore changes
$O_{n+1}$ only by a $d$-coboundary, whose symbol vanishes.

Now suppose $G\equiv1$ modulo $\hbar^{n-1}$ and write $D$
for its coefficient of $\hbar^{n-1}$. The coefficient of
$m$ at this order changes by $[D,m_0]=-dD$, so it is
preserved precisely when $dD=0$. Factoring out
$\exp(\hbar^{n-1}D)$ gives \eqref{eq:G}, and expanding the
action through order $n$ gives \eqref{eq:G-effect}.
\end{proof}

\begin{proof}[Proof of Proposition~\ref{prop:orders}]
(a) Regard $m$ as a polynomial in $\hbar$ of degree at most
$n$. Since
\[
\tfrac12[m,m]=\hbar^{n+1}O_{n+1}+O(\hbar^{n+2}),
\]
the graded Jacobi identity $[m,[m,m]]=0$ gives
$dO_{n+1}=0$. By Theorem~\ref{thm:symbol},
$\J_{n+1}=\bar O_{n+1}$ is therefore a variational
trivector, and \eqref{eq:extend} has a solution if and
only if $\J_{n+1}=0$.

Taking symbols and writing
$\beta=\sum_{i=1}^n\hbar^i\bar m_i$, we obtain
\begin{equation}\label{eq:jacobiator-beta}
\tfrac12[\beta,\beta]
=\hbar^{n+1}\J_{n+1}+O(\hbar^{n+2}).
\end{equation}
The left-hand side is the Jacobiator of $\beta$.
Since $\beta=\hbar\pi+O(\hbar^2)$, the graded Jacobi
identity for $\beta$ gives $[\pi,\J_{n+1}]=0$.

(b) With $m_1,\ldots,m_{n-1}$ fixed, all lifts through
order $n$ are of the form $m'=m+\hbar^np$, where $dp=0$.
Since $2n>n+1$, replacing $m$ by $m'$ changes $O_{n+1}$
by $[m_1,p]$. Taking symbols gives
\begin{equation}\label{eq:variation}
\J_{n+1}(m')=\J_{n+1}(m)+d_\pi P,
\qquad P=\bar p.
\end{equation}
Every variational bivector occurs as $P$ by
Theorem~\ref{thm:symbol}, proving (b).

(c) Choose an extendible counterterm $m_n$.
By \eqref{eq:variation}, another counterterm $m_n+p$
is extendible precisely when $d_\pi P=0$.
By Lemma~\ref{lem:change}, equivalent counterterms give
the same class $[P]\in H^2_\pi$. Conversely, if
$P'-P=-d_\pi D$ for a variational vector field $D$,
then $p'-p-[D,m_1]$ is a $d$-cocycle with zero symbol
and hence a $d$-coboundary. Thus \eqref{eq:G-effect}
relates the two counterterms.
\end{proof}

For $n=2$ the congruence condition in
Proposition~\ref{prop:orders}(c) is automatic. Thus, with
$m_1$ fixed, part (c) classifies the extendible second-order
terms up to all changes of variables preserving $m_1$.

In \S\ref{sec:family} we will use part (a) to construct lifts
by prescribing the $\lambda$-brackets of the generators. To
compute $\J_{n+1}$ it suffices to evaluate the Jacobiator on
triples of generators, since $\J_{n+1}$ is a variational
trivector. Each term in \eqref{eq:jacobiator} involves two
brackets divisible by $\hbar$, so knowing the bracket modulo
$\hbar^{n+1}$ determines the Jacobiator modulo $\hbar^{n+2}$.

Once $\J_{n+1}=0$, we may prescribe the values of
$\bar m_{n+1}$ on pairs of generators arbitrarily, subject
only to skew-symmetry. Indeed, starting with any solution of
\eqref{eq:extend}, the difference between the prescribed and
actual values on generators extends uniquely to a variational
bivector. By Theorem~\ref{thm:symbol} this bivector is the
symbol of a $d$-cocycle, which we may add to $m_{n+1}$.
\section{Quantization to Third Order}\label{sec:family}

From now on $N\ge6$ and $A=A_N$, with generators $T$, $J_x$
and $U\in\U$ as in the introduction. The only nonlinear bracket
in \eqref{eq:intro-pva} is
\[
\{X_\mu Y\}=C,\qquad C=\sum_a J_{e_a}J_{e^a}.
\]
We begin by examining what the Jacobi identity requires of $C$.
The same calculation with the normally ordered Casimir will
explain why the critical level enters the quantization problem.

\subsection{The Poisson Vertex Algebra}\label{sec:example}

Let $\pi$ be the bracket on $A$ obtained by extending
\eqref{eq:intro-pva} by sesquilinearity, skew-symmetry and the
Leibniz rules. In particular,
\begin{equation}\label{eq:other-order}
\{J_x{}_\lambda T\}=\lambda J_x,\qquad
\{U_\lambda T\}=\bigl((w_U-1)\dd+w_U\lambda\bigr)U,\qquad
\{Y_\lambda X\}=-C.
\end{equation}
Recall that $w_X=\tfrac12$ and $w_U=\tfrac52$ for
$U\in\U\setminus\{X\}$.

If we set $\{X_\mu Y\}=0$ for the moment, the remaining brackets
are those of the centerless Virasoro conformal algebra acting on
the current conformal algebra of $\sltwo$ and on the modules
$\C[\dd]U$. The currents have conformal weight one and the
fields $U$ have weights $w_U$. Thus, on restoring the bracket
$\{X_\mu Y\}=C$, we need only check the Jacobi identity on
triples of generators containing both $X$ and $Y$.

Since the currents commute with $X$ and $Y$, the Jacobi identity
on $(J_x,X,Y)$ requires that
\[
\{J_x{}_\lambda C\}=0.
\]
This follows from the invariance of the Casimir tensor
$\sum_a e_a\otimes e^a$. On $(U,X,Y)$ all terms vanish, since
each $U\in\U$ commutes with the currents and hence with $C$.

On $(T,X,Y)$ the Jacobi identity compares two computations of
the action of $T$ on $C$. Acting on the two current factors
and using the Leibniz rule gives
\[
\{T_\lambda C\}=(\dd+2\lambda)C.
\]
On the other hand, acting on $X$ and $Y$ gives
\begin{align*}
\{X_\mu\{T_\lambda Y\}\}+\{\{T_\lambda X\}_{\lambda+\mu}Y\}
&=(\dd+\mu+w_Y\lambda)C
  +\bigl((w_X-1)\lambda-\mu\bigr)C\\
&=\bigl(\dd+(w_X+w_Y-1)\lambda\bigr)C.
\end{align*}
These agree precisely because $w_X+w_Y=3$. This proves that
$\pi$ is a Poisson vertex bracket on $A$.

Thus the two properties of $C$ that enter the Jacobi identity
are its invariance under the currents and the fact that it is
a primary field of weight two for $T$. In a quantization,
computing either action on the two current factors requires
the Wick formula in place of the Leibniz rule.

\subsection{A Family of Second-Order Lifts}
\label{subsec:grading}\label{subsec:prescribed}

We replace $C$ by the normally ordered Casimir and allow
central terms in the Virasoro and current brackets. More
precisely, for $k,\gamma\in\C$ we seek lifts with
\begin{equation}\label{eq:family}
\begin{aligned}
[T_\lambda T]&=\hbar(\dd+2\lambda)T
                 +\gamma\hbar^2\lambda^3\vac,\\
[T_\lambda J_x]&=\hbar(\dd+\lambda)J_x,\qquad
[T_\lambda U]=\hbar(\dd+w_U\lambda)U,\\
[J_x{}_\lambda J_y]&=\hbar J_{[x,y]}
                 +k\hbar^2\kappa(x,y)\lambda\vac,\\
[X_\lambda Y]&=\hbar\cc,\qquad
\cc=\sum_a\nn{J_{e_a}J_{e^a}} .
\end{aligned}
\end{equation}
All other brackets on generators vanish or are determined by
skew-symmetry. A lift realizes \eqref{eq:family} through order
$n$ if these identities hold modulo $\hbar^{n+1}$.

The normally ordered product in the definition of $\cc$ is
that of the lift itself. Nevertheless, the factor of $\hbar$
in front of $\cc$ allows us to prescribe the brackets
\eqref{eq:family} one order at a time. Once $m_0,\ldots,m_{n-1}$
are known, the coefficient of $\hbar^{n-1}$ in $\cc$ is known
as well, so \eqref{eq:family} determines the desired value of
$\bar m_n$ on $(X,Y)$.

The proposed brackets suggest a grading independent of
conformal weight. We want $\hbar\pi$ to preserve total degree.
Giving $\hbar$ degree two and $\dd$ and the formal variables
degree zero forces $T$ and the currents to have degree two.
Then $C$ has degree four, so we need $|X|+|Y|=6$. We take
\begin{equation}\label{eq:degree}
|T|=|J_x|=|\hbar|=2,\qquad |U|=3\quad(U\in\U),\qquad
|\dd|=|\lambda|=|\mu|=|\nu|=0.
\end{equation}
In particular, both central terms in \eqref{eq:family} have
the same degree as the corresponding linear terms.

Write $A=\bigoplus_{s\ge0}A_s$ for this grading. We have
$A_0=\C\vac$ and $A_1=0$. The space $A_2$ is spanned by $T$,
the currents and their derivatives, and $A_3$ by the fields
in $\U$ and their derivatives. A cochain has \emph{degree $r$}
if it raises the total degree of its inputs by $r$. The
differential $d$ and the symbol map preserve degree, while
brackets add degrees. In particular, $\pi$ and $d_\pi$ both
have degree $-2$.

A lift is \emph{homogeneous} if $m_i$ has degree $-2i$ for
each $i$, so that the normally ordered product and the
$\lambda$-bracket preserve total degree. For such a lift,
$O_{n+1}$ and $\J_{n+1}$ have degree $-2(n+1)$. Consequently,
if \eqref{eq:extend} has a solution, its component of degree
$-2(n+1)$ is again a solution. The same projection preserves
any prescribed values of the symbol of that degree.

By Theorem~\ref{thm:symbol} we may choose a $d$-cocycle $m_1$
with symbol $\pi$ and take its component of degree $-2$.
We fix this choice throughout. Every lift, homogeneous or
otherwise, is equivalent to one with first coefficient $m_1$.
Indeed, if $m_1'$ is another choice, then $m_1'-m_1=dD$ for
some $D\in\g^0$, and the change of variables $1+\hbar D$ takes
$m_1'$ to $m_1$. For a homogeneous lift we may take $D$ of
degree $-2$.

We can now realize \eqref{eq:family} through order $2$ for
every $k,\gamma$. Indeed, $\J_2=\tfrac12[\pi,\pi]=0$, and
by the observation at the end of \S\ref{sec:orders} we may
prescribe $\bar m_2$ on pairs of generators. More generally,
whenever a homogeneous lift realizing \eqref{eq:family}
through order $n-1$ extends to order $n$, we may choose a
homogeneous extension realizing the same formulas through
order $n$. The only degree to check beyond the central terms
is that of the coefficient of $\hbar^{n-1}$ in $\cc$, which is
\[
4-2(n-1)=|X|+|Y|-2n,
\]
as required.

Before using the central terms inside normally ordered
products, we verify that $\vac$ remains a vacuum for every
homogeneous lift. Since $\dd\vac=0$, sesquilinearity and
skew-symmetry give $[\vac_\lambda a]=[a_\lambda\vac]=0$.
Homogeneity gives $\nn{\vac\vac}=\vac$, since a correction
of order $\hbar^i$ would have degree $-2i$. Quasi-associativity
\eqref{eq:quasiassoc} with $a=b=\vac$ now shows that the
operator $L(c)=\nn{\vac c}$ satisfies $L^2=L$. As $L$ is the
identity modulo $\hbar$, it is invertible and hence equal to
the identity. Finally, $\nn{c\vac}=c$ by \eqref{eq:quasicomm}.

\subsection{The Critical Level}

We now ask which of these second-order lifts extend to third
order. The two central terms in \eqref{eq:family} play quite
different roles in the answer.

\begin{proposition}\label{prop:J3}
For every $\gamma\in\C$, a homogeneous lift realizing
\eqref{eq:family} through order $2$ extends to order $3$ if
and only if $k=-2$. At this level we may choose the extension
to be homogeneous and to realize \eqref{eq:family} through
order $3$.
\end{proposition}

\begin{proof}
We compute the Jacobiator for a homogeneous lift realizing
\eqref{eq:family} through order $n$. We need $n=2$ here and
will use the same calculation with $n=3$ in \S\ref{sec:h3}.

As in \S\ref{sec:example}, it suffices to consider triples
containing both $X$ and $Y$. Indeed, the central terms in the
Virasoro and current brackets preserve the Jacobi identities
among the linear brackets. Moreover, $[U_\lambda\cc]=0$ for
every $U\in\U$ by the Wick formula, since $[U_\lambda J_x]=0$.
Thus only the triples $(J_x,X,Y)$ and $(T,X,Y)$ remain, up to
permutation.

Write $[\hbar^n]$ for extraction of the coefficient of $\hbar^n$.
Substituting $[X_\mu Y]=\hbar\cc$ into the Jacobiator and using
Proposition~\ref{prop:orders}(a), we obtain
\begin{align}
(\J_{n+1})_{\lambda,\mu}(J_x,X,Y)
 &= [\hbar^n]\,[J_x{}_\lambda\cc],
 \label{eq:jac-JXY}\\
(\J_{n+1})_{\lambda,\mu}(T,X,Y)
 &= [\hbar^n]\bigl([T_\lambda\cc]
       -\hbar(\dd+2\lambda)\cc\bigr).
 \label{eq:jac-TXY}
\end{align}
In the second equation the actions of $T$ on $X$ and $Y$
combine just as in \S\ref{sec:example}, since $w_X+w_Y=3$.
The factor of $\hbar$ in $[X_\mu Y]$ accounts for the shift
from $n+1$ to $n$ in both equations. In particular, all the
brackets on the right can be computed in the given lift,
modulo $\hbar^{n+1}$.

Consider first the action of $J_x$ on $\cc$. In the Wick
formula \eqref{eq:wick}, the normally ordered products of
two currents cancel by invariance of the Casimir tensor.
This cancellation uses only the bilinearity of the normally
ordered product. The two central terms contribute
$2k\hbar^2\lambda J_x$. The integral contributes
\[
\hbar\sum_a\int_0^\lambda
 [J_{[x,e_a]}{}_\nu J_{e^a}]\,d\nu
=\hbar^2\lambda\sum_a J_{[[x,e_a],e^a]}
=4\hbar^2\lambda J_x.
\]
Here the central part of the integrand vanishes because
$\sum_a\kappa([x,e_a],e^a)=\tr(\ad x)=0$, and the last
equality uses the fact that the quadratic Casimir for the
trace form acts by $4$ on the adjoint representation of
$\sltwo$. Thus
\begin{equation}\label{eq:wick-J}
[J_x{}_\lambda\cc]=2(k+2)\hbar^2\lambda J_x.
\end{equation}

For the action of $T$, the two normally ordered terms in
\eqref{eq:wick} give $\hbar(\dd+2\lambda)\cc$. Since
$[T_\lambda J_x]=\hbar(\dd+\lambda)J_x$, sesquilinearity
gives the integral term
\begin{align*}
\hbar\sum_a\int_0^\lambda
(\lambda-\nu)[J_{e_a}{}_\nu J_{e^a}]\,d\nu
&=3k\hbar^3\int_0^\lambda(\lambda-\nu)\nu\,d\nu\,\vac\\
&=\tfrac12 k\hbar^3\lambda^3\vac.
\end{align*}
This time the current term vanishes by symmetry of the
Casimir tensor, since $\sum_a[e_a,e^a]=0$, and the central
term survives with a factor of $\dim\sltwo=3$. Hence
\begin{equation}\label{eq:wick-T}
[T_\lambda\cc]=\hbar(\dd+2\lambda)\cc
                +\tfrac12 k\hbar^3\lambda^3\vac.
\end{equation}

The two Wick contractions therefore enter the Jacobi identity
at different orders. For $n=2$, the correction in
\eqref{eq:wick-T} does not yet contribute, while
\eqref{eq:jac-JXY} and \eqref{eq:wick-J} give
\begin{equation}\label{eq:critical}
(\J_3)_{\lambda,\mu}(J_x,X,Y)=2(k+2)\lambda J_x.
\end{equation}
Thus $\J_3=0$ precisely when $k=-2$. The result follows from
Proposition~\ref{prop:orders}(a) and the construction in
\S\ref{subsec:grading}.
\end{proof}

The shift $k\mapsto k+2$ in \eqref{eq:wick-J} is the familiar
shift by the dual Coxeter number in the Sugawara construction
\cite{Kac98}. At the critical level $k=-2$, the normally
ordered Casimir is central in the affine vertex algebra
\cite{FF92}. The same choice of level leaves a nonzero scalar
term in \eqref{eq:wick-T}. We will return to this term in
\S\ref{sec:h3}.

For each $\gamma\in\C$ we now fix a homogeneous lift
\begin{equation}\label{eq:reference}
m^\gamma=m_0+\hbar m_1+\hbar^2a_\gamma+\hbar^3b_\gamma
\pmod{\hbar^4}
\end{equation}
realizing \eqref{eq:family} through order $3$ at $k=-2$.
We use these lifts as references when comparing different
quantizations. Since they share the same first coefficient,
$a_\gamma-a_0$ is a $d$-cocycle. Its symbol on generators
can be nonzero only on $(T,T)$, since the order-$\hbar^2$
term in $[X_\lambda Y]$ depends only on $m_1$. Thus
\begin{equation}\label{eq:agamma}
\overline{a_\gamma-a_0}=\gamma\Vir,\qquad
\Vir_\lambda(T,T)=\lambda^3\vac,
\end{equation}
where $\Vir\in\pv^2_{-4}(A)$ vanishes on all other pairs of
generators.

The restriction of $\Vir$ to the Virasoro subalgebra
represents the usual central extension \cite{BDSK20}.
On all of $A$, the identity $d_\pi\Vir=0$ follows from
\eqref{eq:variation}, since both second-order lifts extend to
third order.

To compare these lifts with other homogeneous lifts, we return
to the grading \eqref{eq:degree}. Since a variational polyvector
is determined by finitely many values on generators, it is a
finite sum of homogeneous components. Thus
$\pv^k(A)=\bigoplus_r\pv^k_r(A)$ and
$H^k_\pi=\bigoplus_r\hp kr$, where
\begin{equation}\label{eq:Hpi-graded}
\hp kr=
\frac{\ker\bigl(d_\pi\colon\pv^k_r(A)
                     \to\pv^{k+1}_{r-2}(A)\bigr)}
     {d_\pi\pv^{k-1}_{r+2}(A)}.
\end{equation}
For $u\in H^k_\pi$ we write $u_r$ for its component in $\hp kr$.

With $a_0$ as origin, our family gives the classes
$\gamma[\Vir]\in\hp2{-4}$. By Proposition~\ref{prop:orders}(c),
to decide whether these account for all homogeneous second-order
terms that extend to third order, we must determine whether
$[\Vir]$ spans $\hp2{-4}$.

\section{Classification of the Second-Order Terms}\label{sec:h2}

In Section \S\ref{sec:family} we constructed a one-parameter family
of homogeneous second-order lifts of $\pi$ which extend to
third order. We now show that, up to equivalence, this family
exhausts all such lifts. By Proposition~\ref{prop:orders} and
\eqref{eq:agamma}, it suffices to show that $\hp2{-4}$ is
spanned by the class of the Virasoro cocycle $\Vir$. We also
compute the cohomology in lower degrees, which will be needed
in \S\ref{sec:all} to treat arbitrary lifts.

\begin{proposition}\label{prop:H2}
The second variational Poisson cohomology of $\pi$ in degrees
$r\le-4$ is given by
\begin{equation}\label{eq:line}
\hp2r=
\begin{cases}
\C\,[\Vir] & r=-4,\\
0 & r<-4.
\end{cases}
\end{equation}
\end{proposition}

The grading \eqref{eq:degree} considerably restricts the
possible values of a bivector $P\in\pv^2_r(A)$ on pairs of
generators. Indeed,
\[
P_\lambda(a,b)\in A_{|a|+|b|+r}[\lambda],
\]
and the total degree of a pair of generators is at most six.
Thus $\pv^2_r(A)=0$ for $r<-6$. For the remaining degrees,
using $A_0=\C\vac$ and $A_1=0$, we obtain the following table
of possible values, up to skew-symmetry, where $U,V\in\U$:
\begin{equation}\label{eq:entries}
\begin{array}{c|ccc}
r & (T,T),\ (T,J_x),\ (J_x,J_y)
  & (T,U),\ (J_x,U) & (U,V) \\ \hline
-4 & \C[\lambda] & 0 & A_2[\lambda]\\
-5 & 0 & \C[\lambda] & 0\\
-6 & 0 & 0 & \C[\lambda]
\end{array}
\end{equation}
Recall that $A_2$ is spanned by $T$, the currents $J_x$
and their derivatives.

The same degree count determines the possible coboundaries.
Since $d_\pi$ has degree $-2$, coboundaries of degree $r$
come from vector fields of degree $r+2$. In degree $-4$
we may therefore shift $T$ and the currents by constants,
and in degree $-5$ we may shift the fields in $\U$ by
constants. There are no nonzero coboundaries in degree $-6$.
For any such infinitesimal shift $D$, we have on generators
\[
[D,\pi]_\lambda(a,b)=D\{a_\lambda b\}.
\]

We begin with the restrictions imposed by the Virasoro
bracket.

\begin{lemma}\label{lem:scalar}
Let $P\in\pv^2_r(A)$ be a cocycle of degree $r\le-4$.
Then
\[
P_\lambda(T,T)=a\lambda+c\lambda^3,\qquad
P_\lambda(T,U)=b_U\lambda\quad(U\in\U)
\]
for some $a,c,b_U\in\C$. The linear terms can be removed
by adding a coboundary.
\end{lemma}

\begin{proof}
Let $V=T$ or $V\in\U$, and put $w=w_V$, with $w_T=2$.
In either case $g(\lambda)=P_\lambda(T,V)$ is scalar.
Since $\{T_\lambda V\}=(\dd+w\lambda)V$, the cocycle
condition \eqref{eq:dpiP} on $(T,T,V)$ reads
\begin{equation}\label{eq:TTV}
(\lambda+w\mu)g(\lambda)-(\mu+w\lambda)g(\mu)
=(\lambda-\mu)g(\lambda+\mu).
\end{equation}
Setting $\mu=0$ gives $g(0)=0$. Comparing the coefficients
of $\mu$ gives
\[
\lambda g'(\lambda)=(w+1)g(\lambda)-w\lambda g'(0).
\]
Hence every nonlinear monomial in $g$ has degree $w+1$.
Of the three possible weights $2,\tfrac12,\tfrac52$, only
$w=2$ admits such a monomial, namely $\lambda^3$.

Finally, shifting $V$ by a constant $s$ contributes
$w_Vs\lambda$ to the value on $(T,V)$, so the linear
terms are coboundaries.
\end{proof}

\begin{lemma}\label{lem:H2-low}
$\hp2{-6}=\hp2{-5}=0$.
\end{lemma}

\begin{proof}
Let $P\in\pv^2_r(A)$ be a cocycle.

\emph{Degree $-6$.}
By \eqref{eq:entries}, the only possible nonzero values
are $P_\lambda(U,V)=z(\lambda)$ for $U,V\in\U$.
The cocycle condition on $(T,U,V)$ at $\mu=0$ gives
\[
(w_U-1)z(\lambda)+w_Vz(0)=0.
\]
Since $w_U\ne1$, the polynomial $z$ is constant, and hence
\[
(w_U+w_V-1)z=0.
\]
The only pair for which $w_U+w_V=1$ is $U=V=X$, in which
case skew-symmetry forces $z=0$.

\emph{Degree $-5$.}
By Lemma~\ref{lem:scalar} we may assume that
$P_\lambda(T,U)=0$ for every $U\in\U$. It remains to
consider $P_\lambda(J_x,U)$. The cocycle condition on
$(J_x,J_y,U)$ reduces to
\[
P_{\lambda+\mu}(J_{[x,y]},U)=0.
\]
Since $\sltwo$ is perfect, these values vanish as well.
\end{proof}

It remains to consider degree $-4$. The essential point is
that a change of level in the current algebra would require
a compensating change in the bracket of $X$ and $Y$, which
is incompatible with the Jacobi identity on $(X,X,Y)$.

\begin{lemma}\label{lem:rigidity}
Every closed bivector $P\in\pv^2_{-4}(A)$ is cohomologous
to $c\Vir$ for some $c\in\C$.
\end{lemma}

\begin{proof}
By Lemma~\ref{lem:scalar}, we may assume that
$P_\lambda(T,T)=c\lambda^3$. We next eliminate the values
of $P$ on pairs $(T,J_x)$. Put
\[
Z_\lambda(x,y)=P_\lambda(J_x,J_y).
\]
The cocycle condition on $(T,J_x,J_y)$ at $\mu=0$ gives
\[
P_\lambda(T,J_{[x,y]})=\lambda Z_0(x,y).
\]
Since $Z_0$ is alternating and the bracket
$\bigwedge^2\sltwo\to\sltwo$ is an isomorphism, there
exists $\xi\in\sltwo^*$ such that $Z_0(x,y)=\xi([x,y])$.
Subtracting the coboundary $[D,\pi]$ with $D(J_x)=\xi(x)$
and $D$ zero on the remaining generators, we may therefore
assume that
\[
Z_0=0,\qquad P_\lambda(T,J_x)=0.
\]

By \eqref{eq:entries}, it remains to determine $Z_\lambda$
and the values of $P$ on pairs of fields in $\U$.
These are coupled by the Casimir in $\{X_\lambda Y\}=C$.
For $U,V\in\U$, the cocycle condition on $(J_x,U,V)$
reduces to
\[
\{J_x{}_\lambda P_\mu(U,V)\}
+P_\lambda(J_x,\{U_\mu V\})=0.
\]
At $\lambda=0$ the second term vanishes by $Z_0=0$ and
the Leibniz rule. Thus $P_\mu(U,V)$ is invariant under
the zero modes of the currents. Since $A_2$ is spanned
by $T$, the currents and their derivatives, and the adjoint
representation of $\sltwo$ has no nonzero invariants,
we have
\[
P_\mu(U,V)=f_{UV}(\dd,\mu)T
\]
for some $f_{UV}\in\C[\dd,\mu]$.

Using $\{J_x{}_\lambda T\}=\lambda J_x$, the same cocycle
condition now reads
\[
\lambda f_{UV}(\dd+\lambda,\mu)J_x
+P_\lambda(J_x,\{U_\mu V\})=0.
\]
In particular, $f_{UV}=0$ whenever $\{U_\mu V\}=0$.
For $(U,V)=(X,Y)$, the Leibniz rule gives
\[
P_\lambda(J_x,C)
=2\sum_a Z_\lambda(x,e_a)J_{e^a}.
\]
Pairing the current coefficients with $y\in\sltwo$ using
$\kappa$, we obtain
\begin{equation}\label{eq:rigid}
\lambda f_{XY}(\dd+\lambda,\mu)\kappa(x,y)
+2Z_\lambda(x,y)=0.
\end{equation}
Since $Z_\lambda$ is independent of $\dd$ and $\mu$,
$f_{XY}$ must be a constant $f_0$. Hence
\[
P_\mu(X,Y)=f_0T,\qquad
P_\lambda(J_x,J_y)=-\tfrac12 f_0\lambda\kappa(x,y).
\]

Finally, the cocycle condition on $(X,X,Y)$ gives,
by \eqref{eq:other-order},
\[
0=f_0\bigl(\{X_\lambda T\}-\{X_\mu T\}\bigr)
=\tfrac12 f_0(\lambda-\mu)X.
\]
Thus $f_0=0$, leaving only $P=c\Vir$.
\end{proof}

\begin{proof}[Proof of Proposition~\ref{prop:H2}]
The vanishing in degrees below $-6$ follows from the
grading, and Lemma~\ref{lem:H2-low} gives the vanishing
in degrees $-6$ and $-5$. In degree $-4$, we have already
seen in \S\ref{sec:family} that $d_\pi\Vir=0$, and
Lemma~\ref{lem:rigidity} shows that $[\Vir]$ spans
$\hp2{-4}$. Finally, $\Vir$ is not exact, since every
coboundary in degree $-4$ is at most linear in $\lambda$
on $(T,T)$, whereas $\Vir_\lambda(T,T)=\lambda^3\vac$.
\end{proof}

\section{The Fourth-Order Obstruction}\label{sec:h3}

\subsection{Homogeneous Lifts}

By Proposition~\ref{prop:H2} and \eqref{eq:agamma}, the reference
lifts $m^\gamma$ of \eqref{eq:reference} exhaust, up to changes of
variables, the homogeneous second-order terms that extend to third
order. We now ask whether, for some $\gamma\in\C$, we can choose
the third-order term so as to obtain a lift through order $4$.
By Proposition~\ref{prop:orders}(b), this is possible if and only if
$[\J_4(m^\gamma)]=0$ in $H^3_\pi$.

\begin{proposition}\label{prop:anomaly}
For every $\gamma\in\C$, we have $\J_4(m^\gamma)=\cA$, where
$\cA\in\pv^3_{-8}(A)$ is the trivector given by
\begin{equation}\label{eq:anomaly}
\cA_{\lambda,\mu}(T,X,Y)=-\lambda^3\vac
\end{equation}
and vanishing on all triples of generators other than permutations
of $(T,X,Y)$.
\end{proposition}

\begin{proof}
Taking $n=3$ and $k=-2$ in \eqref{eq:jac-JXY} and
\eqref{eq:jac-TXY}, we see from \eqref{eq:wick-J} that
the current contribution vanishes, while \eqref{eq:wick-T}
gives
\[
(\J_4)_{\lambda,\mu}(T,X,Y)=-\lambda^3\vac .
\]
The result is independent of $\gamma$, since only the
current level enters the Wick contraction in
\eqref{eq:wick-T}.
\end{proof}

Thus for every value of the Virasoro central term, the normally
ordered Casimir fails to be primary of weight two. Can a third-order
counterterm cancel this anomaly? By \eqref{eq:variation}, we must
solve
\[
d_\pi R=-\cA,\qquad R\in\pv^2(A).
\]

\begin{proposition}\label{prop:nonzero}
The class $[\cA]\in\hp3{-8}$ is nonzero.
\end{proposition}

\begin{proof}
Since $d_\pi$ has degree $-2$, it suffices to consider
$R\in\pv^2_{-6}(A)$. By \eqref{eq:entries}, such a bivector can
take nonzero values only on pairs of generators in $\U$, and
these values are scalar. Write
\[
R_\mu(X,Y)=r(\mu)\vac .
\]
Evaluating \eqref{eq:dpiP} on $(T,X,Y)$ gives
\[
(d_\pi R)_{\lambda,\mu}(T,X,Y)
=\Bigl(
  \bigl(\mu+\tfrac12\lambda\bigr)r(\lambda+\mu)
  -\bigl(\mu+\tfrac52\lambda\bigr)r(\mu)
\Bigr)\vac .
\]
Only the quadratic term $a\mu^2$ of $r(\mu)$ contributes to the
part of total degree three in $\lambda,\mu$, and its contribution is
\[
a\bigl(\tfrac12\lambda^3+2\lambda^2\mu\bigr)\vac .
\]
To cancel the term $-\lambda^3\vac$ in \eqref{eq:anomaly} we would
therefore have to take $a=2$, leaving an unwanted term
$4\lambda^2\mu\vac$.

Equivalently, let $\eps\colon A\to\C$ be the augmentation which
sets all generators and their derivatives to zero, and define
a linear functional on $\pv^3(A)$ by
\[
\ell(B)=
\bigl([\lambda^3\mu^0]-\tfrac14[\lambda^2\mu^1]\bigr)
\eps B_{\lambda,\mu}(T,X,Y),
\]
where $[\lambda^i\mu^j]$ denotes coefficient extraction.
Since $|T|+|X|+|Y|=8$, only the degree $-8$ component of $B$
contributes to $\ell(B)$. The calculation above shows that
$\ell$ vanishes on every coboundary, whereas $\ell(\cA)=-1$.
\end{proof}

We have thus shown that the fourth-order obstruction is constant
and nonzero along the entire line of homogeneous second-order
classes,
\begin{equation}\label{eq:constant}
[\J_4(m^\gamma)]=[\cA]\ne0
\qquad\text{for every }\gamma\in\C .
\end{equation}

\begin{remark}\label{rem:weights}
Here we see the importance of assigning different conformal weights
to $X$ and $Y$. For any $w_X+w_Y=3$, the brackets
\eqref{eq:intro-pva} still define a Poisson vertex algebra, and
Propositions~\ref{prop:J3} and~\ref{prop:anomaly} continue to hold.
For the bivector $R$ whose only nonzero entry, up to skew-symmetry,
is $R_\mu(X,Y)=a\mu^2\vac$, the preceding calculation gives
\[
(d_\pi R)_{\lambda,\mu}(T,X,Y)
=a\bigl((1-w_X)\lambda^3+(3-2w_X)\lambda^2\mu\bigr)\vac .
\]
In particular, if $w_X=w_Y=\tfrac32$, the mixed term disappears
and taking $a=-2$ gives $d_\pi R=-\cA$. In this case the
fourth-order anomaly can be cancelled.
\end{remark}

\subsection{Arbitrary Lifts}\label{sec:all}

It remains to show that second-order terms of other degrees cannot
affect the component of the obstruction in degree $-8$.
For this we determine how the fourth-order obstruction depends
on the second-order class.

Let $m'$ be an arbitrary lift of $\pi$ through order $3$.
After a change of variables we may assume that its first
coefficient is $m_1$ (\S\ref{subsec:grading}). Comparing $m'$
with the reference lift $m^0$, write
\[
m'=m^0+\hbar^2p+\hbar^3q\pmod{\hbar^4}.
\]
Subtracting the equations \eqref{eq:extend} for the two lifts at
orders $2$ and $3$ gives
\begin{equation}\label{eq:compare}
dp=0,\qquad dq=-[m_1,p].
\end{equation}
In particular, $P=\bar p$ is a variational bivector satisfying
$d_\pi P=0$. Write $u=[P]\in H^2_\pi$.

By Proposition~\ref{prop:orders}(c), every class $u\in H^2_\pi$
arises in this way, and two lifts giving the same class can be
made to agree through order $2$ by a change of variables.
Such a change preserves $\J_4$ by Lemma~\ref{lem:change}, while
varying the third-order coefficient changes $\J_4$ by a
$d_\pi$-coboundary by \eqref{eq:variation}. We therefore have
a well-defined map
\[
\Ob_4\colon H^2_\pi\longrightarrow H^3_\pi,\qquad
u\longmapsto[\J_4(m')].
\]

\begin{lemma}\label{lem:quadratic}
There is a linear map $L\colon H^2_\pi\to H^3_\pi$ of degree
$-4$ such that
\begin{equation}\label{eq:quadratic}
\Ob_4(u)=[\cA]+L(u)+\tfrac12[u,u]
\end{equation}
for every $u\in H^2_\pi$.
\end{lemma}

\begin{proof}
By \eqref{eq:extend}, the obstruction at order $4$ is the symbol of
\[
O_4=[m_1,m_3]+\tfrac12[m_2,m_2].
\]
Substituting $m_2=a_0+p$ and $m_3=b_0+q$ and subtracting the
corresponding expression for $m^0$, we obtain
\begin{equation}\label{eq:J4-difference}
\J_4(m')-\cA
=\overline{[m_1,q]+[a_0,p]}+\tfrac12[P,P].
\end{equation}
The first term on the right is a $d_\pi$-cocycle, since all the
other terms are. Its class
\[
L(u)=\Ob_4(u)-[\cA]-\tfrac12[u,u]
\]
depends only on $u$. Moreover, the equations \eqref{eq:compare}
are linear in $(p,q)$, as is the expression
$$\overline{[m_1,q]+[a_0,p]}.$$ Thus $L$ is linear.

If $u$ is homogeneous of degree $r$, we may replace $p$ and $q$
by their components of degrees $r$ and $r-2$, respectively,
without changing $u$ or violating \eqref{eq:compare}. Since
$m_1$ and $a_0$ have degrees $-2$ and $-4$, respectively,
both brackets in the first term on the right of
\eqref{eq:J4-difference} have degree $r-4$.
\end{proof}

\begin{proposition}\label{prop:all}
For every $u\in H^2_\pi$,
\[
\Ob_4(u)_{-8}=[\cA]\ne0 .
\]
In particular, no lift of $\pi$ through order $3$ extends to
order $4$.
\end{proposition}

\begin{proof}
By Proposition~\ref{prop:H2}, we have $u_r=0$ for $r<-4$ and
$u_{-4}=\gamma[\Vir]$ for some $\gamma\in\C$.
Since $L(u_r)$ has degree $r-4$ and $[u_r,u_s]$ has degree
$r+s$, taking the degree $-8$ component of \eqref{eq:quadratic}
gives
\[
\Ob_4(u)_{-8}
=[\cA]+L(u_{-4})+\tfrac12[u_{-4},u_{-4}]
=\Ob_4(u_{-4}).
\]
By \eqref{eq:agamma}, the class $u_{-4}$ is represented by
the reference lift $m^\gamma$. Hence \eqref{eq:constant} gives
\[
\Ob_4(u_{-4})=[\J_4(m^\gamma)]=[\cA]\ne0 .
\] \end{proof}

\begin{proof}[Proof of Theorem~\ref{thm:obstruction}]
We verified in \S\ref{sec:example} that \eqref{eq:intro-pva}
defines a Poisson vertex bracket $\pi$ on $A_N$.
The reference lift $m^0$ of \eqref{eq:reference} gives a
quantization through order $3$, with vacuum $\vac$ by
\S\ref{subsec:grading}. Proposition~\ref{prop:all} rules out
a quantization through order $4$, even without requiring
preservation of the vacuum.
\end{proof}

Theorem~\ref{thm:main} now follows from
Theorem~\ref{thm:obstruction} and
Proposition~\ref{prop:formal-quantization}.

\section{The Two-Loop Anomaly in the Poisson Vertex Sigma Model}\label{sec:physics}

The anomaly \eqref{eq:anomaly} has a transparent origin in perturbative quantum field theory in three dimensions. In \cite{KZ25}, we associated to a freely generated Poisson vertex algebra a holomorphic-topological sigma model on $\mathbb R\times\C$, whose BV action is built from the $\lambda$-bracket\footnote{A perhaps more familiar variant is the two-dimensional Poisson sigma model \cite{CF00}.} \footnote{Recently, this model has been used to reproduce quantizations of affine Poisson vertex algebras and classical principal affine $W$-algebras \cite{GWB26}. The construction has also been generalized to shifted chiral Poisson structures \cite{Zen26}.}. In this section we compute the leading quantum correction to the master equation of the model specified by our bracket $\pi$, and recover the class $[\cA]$, including its coefficient. Nothing in this section is used in the proofs of Theorems~\ref{thm:main} and~\ref{thm:obstruction}.

\begin{figure}[htbp]
\centering
\begin{tikzpicture}[every node/.style={font=\small},
 vertex/.style={draw,circle,fill=black!4,minimum size=23pt,inner sep=1pt},
 internal/.style={-Stealth,line width=.75pt,shorten >=1pt}]
 \node[vertex,label=left:$L$] (L) at (-2.85,0) {$BB$};
 \node[vertex,label=right:$R$] (R) at (2.85,0) {$BB$};
 \node[vertex,label=above left:$U$] (U) at (0,1.38) {$TB$};
 \node[vertex,label={[yshift=-2pt]right:$V$}] (V) at (0,-1.38) {$XY$};
 \draw[internal] (L) -- node[above left]{$1$} (U);
 \draw[internal] (U) -- node[above right]{$2$} (R);
 \draw[internal] (L) -- node[below left]{$3$} (V);
 \draw[internal] (R) -- node[below right]{$4$} (V);
 \draw[internal] (R) -- node[above]{$5$} (L);
 \draw (U) -- ++(0,.70) node[above]{$\bmu$};
 \draw (V) -- ++(-.75,-.55) node[below]{$\bxi$};
 \draw (V) -- ++(.75,-.55) node[below]{$\bups$};
\end{tikzpicture}
\caption{The two-loop bitriangle at order $\hbar^4$. Arrows run from $\bA^a$ to $\bB_a$. The derivative at $U$ acts on edge $2$. Each of the five edges in turn carries the heat kernel.}\label{fig:bitriangle}
\end{figure}
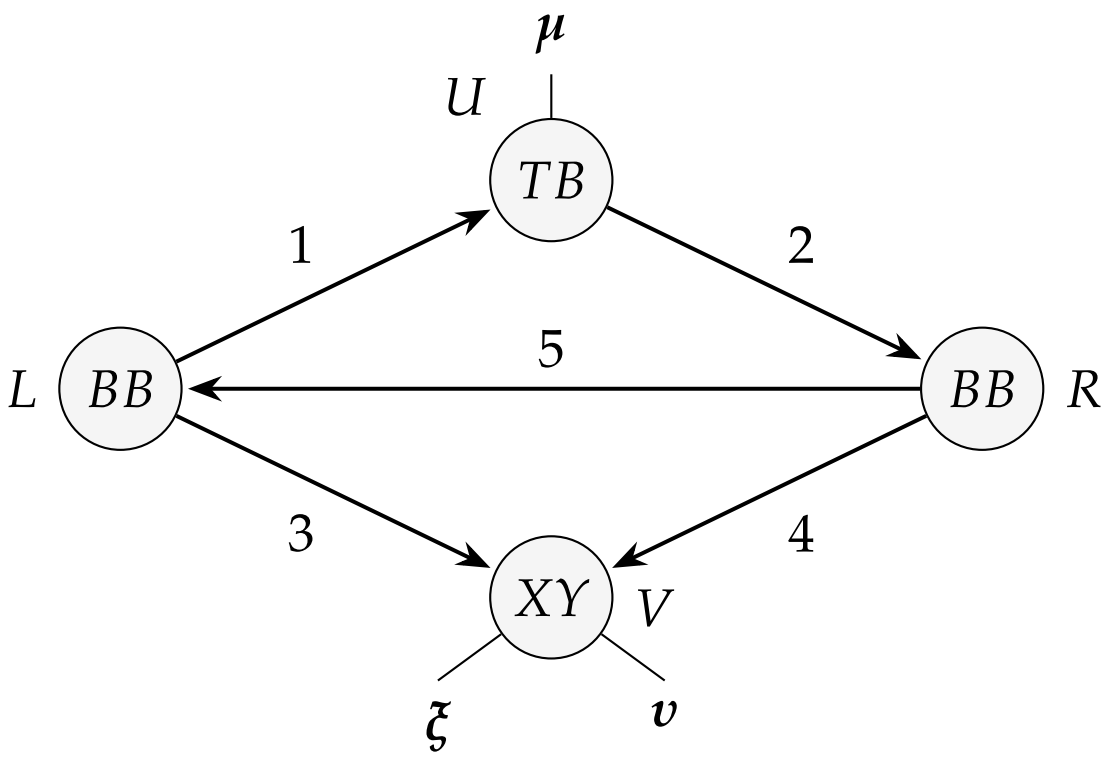

In \S\S\ref{sec:family}--\ref{sec:h3} the anomaly arose in two steps. The Jacobi identity at order $\hbar^3$ forced the currents to the critical level $k=-2$, and a Wick contraction of the resulting central term inside the normally ordered Casimir then produced the term $-\hbar^4\lambda^3\vac$ in the Jacobiator on $(T,X,Y)$. In the bulk calculation below, reflection symmetry makes the one-loop contribution to the local anomaly vanish, so no level has to be chosen. Both ingredients enter a single Feynman graph, the \emph{bitriangle} shown in Figure~\ref{fig:bitriangle}. The loop of currents through three of its vertices produces the trace over the adjoint representation in \eqref{eq:color}, which is how the dual Coxeter number of $\sltwo$ enters, and the two edges into the fourth vertex realize the contraction with $\cc$. Each interaction vertex carries one factor of $\hbar$, so the bitriangle, with four vertices and five edges, is a two-loop graph at order $\hbar^4$.

\subsection{The Field Theory}\label{subsec:sm-fields}
The model lives on $\mathbb R_t\times\C_z$ with differential $d_{\mathrm{HT}}=dt\,\dd_t+d\bar z\,\dd_{\bar z}$, and $\dd=\dd_z$ realizes the translation operator of $A$. We follow the conventions of \cite{KZ25} and encode $\pi$ by
\begin{equation}\label{eq:kz-tensor}
\{\phi^i{}_\lambda\phi^j\}=\Pi^{ji}(\lambda),\qquad \Pi^{ij}(\dd)=\sum_{n\ge0}\Pi^{ij}_n(\phi,\dd\phi,\ldots)\,\dd^n ,
\end{equation}
with derivatives acting to the right; skew-symmetry reads $\Pi^{ij}(\dd)=-(\Pi^{ji}(\dd))^\dagger$. The fields $\phi^i$ and the partial one-forms $\eta_i=\eta_{it}\,dt+\eta_{i\bar z}\,d\bar z$ extend to BV superfields $\bPhi^i$, $\bfeta_i$ of form degrees $0$ and $1$, and the BV action is
\begin{equation}\label{eq:kz-bv}
S_{\mathrm{BV}}=\int\frac{dz}{2\pi i}\,\bfeta_i\,d_{\mathrm{HT}}\bPhi^i+I,\qquad
I=\frac{\hbar}{2}\int\frac{dz}{2\pi i}\sum_{n\ge0}\bfeta_i\,\Pi^{ij}_n(\bPhi,\dd\bPhi,\ldots)\,\dd^n\bfeta_j .
\end{equation}
Since $dz\wedge dt\wedge d\bar z=2i\,dt\wedge dx\wedge dy$ for $z=x+iy$, our normalization of the holomorphic volume form gives
\begin{equation}\label{eq:kz-measure}
\int_{\mathbb R\times\C}\frac{dz}{2\pi i}\,F=\int_{\mathbb R\times\C}[F]_{dt\wedge d\bar z}\,\frac{dt\,d^2z}{\pi},
\end{equation}
and the BV pairing uses the same measure.

Substituting \eqref{eq:intro-pva} into \eqref{eq:kz-bv} gives
\begin{equation}\label{eq:action}
\begin{split}
I=\hbar\int\frac{dz}{2\pi i}\Big(&\bT\bmu\,\dd\bmu+\bB_a\bmu\,\dd\bA^a-\tfrac12f^c_{ab}\bB_c\bA^a\bA^b-\kappa^{ab}\bB_a\bB_b\bxi\bups\\
&+\bX\bigl(\bmu\,\dd\bxi+\tfrac12(\dd\bmu)\bxi\bigr)+\bY\bigl(\bmu\,\dd\bups-\tfrac32(\dd\bmu)\bups\bigr)
+\sum_r\bS_r\bigl(\bmu\,\dd\bsig_r-\tfrac32(\dd\bmu)\bsig_r\bigr)\Big),
\end{split}
\end{equation}
where $[e_a,e_b]=f^c_{ab}e_c$. Here $B_a=J_{e_a}$, $T$, $X$, $Y$, $S_r$ are the fields, $A^a$, $\mu$, $\xi$, $\upsilon$, $\sigma_r$ are their partners, and bold letters denote the corresponding BV superfields. The Jacobi identity for $\pi$ is equivalent to $\{I,I\}_{\mathrm{BV}}=0$.

\subsection{Power Counting}\label{subsec:sm-graphs}
We use the flat heat kernel regularization. Along an edge write $t_e,Z_e$ for coordinate differences and $\alpha$ for heat time. In the order of forms fixed by \eqref{eq:kz-measure}, the heat kernel and propagator are
\begin{equation}\label{eq:kz-heat}
g_\alpha=\frac{e^{-|Z_e|^2/(2\alpha)-t_e^2/(4\alpha)}}{4\sqrt\pi\,\alpha^{3/2}},\qquad K_\alpha=g_\alpha\,dt_e\wedge d\bar Z_e,\qquad
P_{\epsilon,L}=\int_\epsilon^L\frac{g_\alpha}{\alpha}\Bigl(\tfrac12t_e\,d\bar Z_e-\bar Z_e\,dt_e\Bigr)d\alpha ,
\end{equation}
so that $d_{\mathrm{HT}}P_{\epsilon,L}=K_\epsilon-K_L$ and $g_\alpha$ has unit mass for \eqref{eq:kz-measure}. Away from the diagonal, $P_{0,\infty}$ is the bulk propagator of \cite{KZ25}, up to the rescaling $t\mapsto t/\sqrt2$ and the factor $-4\pi i$.

To find the first graph that can contribute to the anomaly, we will follow the powers of $L$ in the quantum master equation as $L\downarrow0$. Let $\dd_P$ denote contraction of a pair of fields with $P$. The effective interaction is
\[
 I_{\epsilon,L}=\log\bigl(e^{\dd_{P_{\epsilon,L}}}e^I\bigr),\qquad
 I[L]=\lim_{\epsilon\downarrow0} I_{\epsilon,L}.
\]
Write $Q_0$ for the differential induced by $d_{\mathrm{HT}}$ and $\Delta_L=\dd_{K_L}$. Grouping the two terms that involve the heat kernel $K_L$ directly, we can write the quantum master equation at scale $L$ as
\[
 Q_0 I[L]+B_L(I[L])=0,\qquad
 B_L(F)=\tfrac12\{F,F\}_L+\Delta_L F .
\]

The logarithm in $I_{\epsilon,L}$ selects connected graphs. In $B_L(I_{\epsilon,L})$ the bracket joins two such graphs by an edge carrying $K_L$, while the Laplacian joins two free legs of the same graph. In either case the result is a connected graph with one \emph{marked} edge carrying $K_L$ and all other edges carrying $P_{\epsilon,L}$.

We evaluate the local anomaly on smooth, compactly supported external fields. To localize vertices with no external legs, multiply the interaction density by a smooth compactly supported function $\chi$ equal to one near the supports of the fields. Denote this interaction by $I^\chi$.

For the analysis of the graph integrals we follow Wang and Williams \cite{WW24}. Writing $P_{\epsilon,L}=\int_\epsilon^L p_\alpha\,d\alpha$, we assign to each edge the form
\[
 \mathcal P_\alpha=K_\alpha-d\alpha\wedge p_\alpha .
\]
Self-loops vanish since the edge differentials pull back to zero. For a connected graph with $e\ge1$ edges, the form obtained by integrating over the vertex positions extends smoothly to the compactified space of square roots of the heat times. In the sector $\alpha_1\le\cdots\le\alpha_e$ this means smoothness up to the boundary in the coordinates
\[
 \rho=\sqrt{\alpha_e},\qquad s_i=\sqrt{\alpha_i/\alpha_{i+1}}\quad(1\le i<e).
\]
For an unmarked graph, top degree in the heat times selects $p_\alpha$ on every edge. As $\epsilon\downarrow0$ we thus integrate a smooth top form over $[0,\sqrt L]\times[0,1]^{e-1}$, giving $I^\chi[L]-I^\chi=O(\sqrt L)$ order by order in $\hbar$. Applying $Q_0$ to the external fields preserves this estimate, and $Q_0 I^\chi$ vanishes on them since $\chi$ is constant near their supports. Thus
\[
 \lim_{L\downarrow0}\bigl(Q_0 I^\chi[L]+B_L(I^\chi[L])\bigr)
 =\lim_{L\downarrow0}\lim_{\epsilon\downarrow0} B_L(I^\chi_{\epsilon,L}).
\]

On the face $\alpha_j=L$ we have $d\alpha_j=0$, so $\mathcal P_{\alpha_j}$ restricts to $K_L$. Taking top degree in the remaining heat times gives exactly the graph with marked edge $j$. In each sector where $\alpha_j$ is largest, this face is $\rho=\sqrt L$. By smoothness, taking $L\downarrow0$ amounts to setting $\rho=0$ with the ratios $s_i$ fixed. Summing over $j$ then gives an integral over positive heat times modulo common rescaling.

Wang and Williams show that only Laman graphs contribute and that the integral depends only on holomorphic jets along the diagonal. Hence $\chi$ drops out. Reflection in the real direction further rules out graphs with an odd number of loops \cite{BG25}. In our case the Laman conditions for $v$ vertices and $e$ edges read
\begin{equation}\label{eq:rank}
 e=2v-3,\qquad e'\le 2v'-3\quad\text{for every subgraph with $v'\ge2$ vertices and $e'$ edges}.
\end{equation}

Each edge uses one $\bfeta$ leg, leaving $2v-e=3$ external $\bfeta$ legs. Since the loop number is $\ell=e-v+1=v-2$, the graph carries $\hbar^v=\hbar^{\ell+2}$ by \eqref{eq:action}. At order $\hbar^2$ the unit mass of $K_L$ gives the tree term $\tfrac12\{I,I\}_{\mathrm{BV}}=0$. The first possible contribution is therefore at order $\hbar^4$, from a two-loop graph with four vertices and five edges.

\subsection{The Bitriangle}\label{subsec:sm-bitriangle}
By \eqref{eq:rank} there are no multiple edges, so the five edges form two triangles sharing an edge. This is the bitriangle of Gaiotto, Kulp and Wu \cite{GKW25}. Let $m$ and $j$ count its vertices $-\kappa^{ab}\bB_a\bB_b\bxi\bups$ and $-\tfrac12f^c_{ab}\bB_c\bA^a\bA^b$. There are $4+m$ even slots and five edges, and contraction preserves the excess of $\bB$ slots over $\bA$ slots, which is at most the number $m-1$ of free even slots. Thus
\[
0\le m-1,\qquad 2m-j\le m-1,\qquad m+j\le4,
\]
so $m=1$ and $j\in\{2,3\}$. For $j=3$ a free current index gives an invariant linear functional on $\sltwo$, hence zero. For $j=2$ the fourth vertex must be $\bB_a\bmu\,\dd\bA^a$, since otherwise four current edges would lie on three vertices, contradicting \eqref{eq:rank}.

Interchanging $L$ and $R$ cancels $2!$, antisymmetry of $f$ cancels the $\tfrac12$ at each $BB$ vertex, and the two ways of attaching edges to $\bB_a\bB_b$ at $V$ give $2$. Since the Killing form of $\sltwo$ is $4\kappa$, the color factor is
\begin{equation}\label{eq:color}
2\kappa^{mn}f^b_{am}f^a_{bn}=2\kappa^{mn}\tr_{\sltwo}(\ad_{e_m}\ad_{e_n})=24 .
\end{equation}
The vertex $U$ supplies one derivative and the two edges carrying $dt_e$ supply two more by integration by parts. Since the fields at $V$ occur as a product, only the cube of the momentum at $U$ appears.

\label{subsec:sm-integral}%
Assign the momenta $(0,\lambda,-\lambda,0)$ to $L,U,V,R$, with $\lambda$ the symbol of $\dd$ on $\bmu$, and orient the edges as $L\to U$, $U\to R$, $L\to V$, $V\to R$, $R\to L$, taking differences head minus tail (edge $4$ runs against the arrow; the kernels are even). Deleting the root $R$, let $\mathsf N$ be the incidence matrix with columns $L,U,V$, and put
\[
S_\alpha=\operatorname{diag}(\alpha_e),\qquad
\Gamma^\top=\begin{pmatrix}1&1&0&0&1\\0&0&1&1&1\end{pmatrix},\qquad Q_\alpha=\Gamma^\top S_\alpha\Gamma ,
\]
so that the columns of $\Gamma$ span $\ker\mathsf N^\top$. With $a=\alpha_1+\alpha_2$ and $b=\alpha_3+\alpha_4$, we have $\Psi=\det Q_\alpha=ab+\alpha_5(a+b)$.

Put $u=S_\alpha^{-1}\bar Z/2$ and $\mathcal G=\prod_i g_{\alpha_i}$. Since $Z=\mathsf N z$ in the relative holomorphic coordinates $z$, we have $\nabla_z\mathcal G=-\mathsf N^\top u\,\mathcal G$ and $\Gamma^\top S_\alpha u=0$. Hence
\[
 u\,\mathcal G=-S_\alpha^{-1}\mathsf N(\mathsf N^\top S_\alpha^{-1}\mathsf N)^{-1}\nabla_z\mathcal G,
 \qquad \nabla_z u_i=0 .
\]
The second identity lets us integrate by parts repeatedly, moving all the holomorphic derivatives onto the external fields. In momentum variables this replaces $u$ by the unique solution of $\mathsf N^\top u=(0,\lambda,-\lambda)^\top$, $\Gamma^\top S_\alpha u=0$, namely $u=(x+\lambda,x,y-\lambda,y,x+y)^\top$ with
\begin{equation}\label{eq:cycles}
F:=ax+\alpha_5(x+y)=-\lambda\alpha_1,\qquad G:=by+\alpha_5(x+y)=\lambda\alpha_3 .
\end{equation}
The derivative on edge $2$ acts at its tail and contributes $u_2=x$.

Integrating the five Gaussians over the three relative positions gives $1/(16\pi\Psi^{3/2})$. Here we use the identity $\det(\mathsf N^\top S_\alpha^{-1}\mathsf N)\cdot\det S_\alpha=\Psi$, which follows by expansion in minors. The marked edge $j$ carries $dt_j\wedge d\bar Z_j$, and each other edge carries
\[
\frac{t_i}{2\alpha_i}\,d\bar Z_i-2u_i\,dt_i .
\]
Two of these, say $i\ne k$, must supply $d\bar Z$. The projection formula \cite{BH25} gives
\[
\mathbb E\,\frac{t_it_k}{4\alpha_i\alpha_k}=-\tfrac12\bigl(\Gamma Q_\alpha^{-1}\Gamma^\top\bigr)_{ik}.
\] For the signs, order the odd slots as $(1,3,\bmu,2,\bxi,\bups,5,4)$: moving the numbered slots to the front costs $-1$, which cancels the signs of the vertices $BB$, $BB$, $XY$, and the marked contraction contributes $(-1)^{j-1}$. Let $M_{j;ik}$ be the $6\times6$ matrix of incidence rows, placed in the $dt$ or $d\bar z$ column of each vertex, in edge order and with both rows for the marked edge. The coefficient $W_j$ of the volume form is then
\begin{align*}
\Psi W_j&=\sum_{\substack{i<k\\ i,k\ne j}}\frac{(-1)^j}{2}\,\det M_{j;ik}\,\bigl(\Gamma\operatorname{adj}(Q_\alpha)\Gamma^\top\bigr)_{ik}\prod_{l\notin\{i,j,k\}}2u_l,\\
\Psi\,(W_1,\ldots,W_5)&=2\lambda\bigl(F,\ -\lambda a-F,\ -G,\ -\lambda b+G,\ -\lambda\alpha_5\bigr)=-2\lambda^2(\alpha_1,\ldots,\alpha_5),
\end{align*}
by \eqref{eq:cycles}.

\emph{Example ($j=5$).} Expanding along the marked rows $dt_L,d\bar z_L$ leaves two $2\times2$ blocks, one for edges $1,2$ at $U$ and one for edges $3,4$ at $V$. In column order $(dt,d\bar z)$ both blocks are $\left(\begin{smallmatrix}0&1\\-1&0\end{smallmatrix}\right)$ for $(i,k)=(1,3)$, so $\det M_{5;13}=1$. Each pair must supply one $d\bar Z$ for the determinant to be nonzero, and switching the choice in either pair reverses its sign. Since $\bigl(\Gamma\operatorname{adj}(Q_\alpha)\Gamma^\top\bigr)_{ik}=-\alpha_5$ in all four cases, we obtain
\[
\Psi W_5=2\alpha_5(u_2-u_1)(u_4-u_3)=-2\alpha_5\lambda^2.
\]

The factor $\alpha_j$ is the Jacobian of projective volume on the face $\{\alpha_j=L\}$ of $[0,L]^5$, and these faces cover the positive heat times up to rescaling. Since $\Psi^{-5/2}$ has degree $-5$ and $x$ degree $0$, we may integrate over the slice $\alpha_5=1$ instead. Including the derivative at $U$, the result is
\[
-\frac{\lambda^2}{8\pi}\int_{(0,\infty)^4}\frac{x\,d\alpha_1\,d\alpha_2\,d\alpha_3\,d\alpha_4}{(ab+a+b)^{5/2}} .
\]
By \eqref{eq:cycles}, $x=-\lambda((b+1)\alpha_1+\alpha_3)/(ab+a+b)$, whose average over $0<\alpha_1<a$, $0<\alpha_3<b$ is $-\lambda/2$, and
\[
\int_0^\infty\!\!\int_0^\infty\frac{ab\,db\,da}{(ab+a+b)^{5/2}}=\frac43\int_0^\infty\frac{\sqrt a\,da}{(1+a)^2}=\frac{2\pi}{3}.
\]
The graph integral is therefore $\lambda^3/24$.

\subsection{The Anomaly and Local Corrections}\label{subsec:sm-anomaly}
Multiplying by the color factor $24$ and by $\hbar^4$, the local two-loop term in the quantum master equation is
\begin{equation}\label{eq:answer}
\boxed{\ \hbar^4\int_{\mathbb R\times\C}\frac{dz}{2\pi i}\,(\dd^3\bmu)\,\bxi\bups\ }\,.
\end{equation}
The ordered factors $(\bmu,\bxi,\bups)$ correspond to $(T,X,Y)$, and with our conventions this is exactly the Jacobiator \eqref{eq:anomaly}.

\label{subsec:sm-local}%
We now show that no local correction can cancel the anomaly.
A local correction replaces $\hbar\Pi$ by
\[
\hbar\Pi+\hbar^2\Pi_{(2)}+\hbar^3\Pi_{(3)}+O(\hbar^4),
\]
where the $\Pi_{(i)}$ are skew-adjoint differential operators
with differential polynomial coefficients. Let $P$ and $R$
be the bivectors corresponding to $\Pi_{(2)}$ and $\Pi_{(3)}$,
respectively.

By reflection symmetry, all one-loop contributions vanish.
At order $\hbar^3$ only the tree with one insertion of $P$
contributes. At order $\hbar^4$ we have the trees with one
insertion of $R$ or two insertions of $P$, together with the
bitriangle. Since the latter already has four vertices, its
contribution at this order is unchanged. With the conventions
of \eqref{eq:jacobiator}, the quantum master equation therefore
requires
\[
d_\pi P=0,\qquad d_\pi R+\tfrac12[P,P]+\cA=0.
\]
By the first equation, $P$ represents a class $u\in H^2_\pi$.
Proposition~\ref{prop:H2} gives $u_r=0$ for $r<-4$ and
$u_{-4}=\gamma[\Vir]$ for some $\gamma\in\C$. Hence
\[
[u,u]_{-8}=[u_{-4},u_{-4}]=0,
\]
since $\Vir$ takes scalar values on pairs of generators.
Passing to cohomology in the second equation and taking the
component of degree $-8$ now gives $[\cA]=0$, contradicting
Proposition~\ref{prop:nonzero}.

Thus no choice of local counterterms can remove the anomaly, and we have recovered the obstruction from the three-dimensional field theory (including the numerical coefficient!).

\end{document}